\documentclass[11pt]{amsart}
\usepackage[T1]{fontenc}
\usepackage[margin=3cm]{geometry}
\usepackage{amsmath,amssymb,amsthm}
\usepackage{tikz}
\usepackage[hidelinks]{hyperref}
\numberwithin{equation}{section}
\newtheorem{theorem}{Theorem}[section]
\newtheorem{proposition}[theorem]{Proposition}
\newtheorem{lemma}[theorem]{Lemma}

\title[Higher multiplicity convergence in manifolds]{Mean curvature flow with higher multiplicity convergence in manifolds}

\author{Jingwen Chen}
\address{Department of Mathematics, Faculty of Science,
University of Macau,\newline
E11, Avenida da Universidade, Taipa,
Macau}
\email{jingwenchen@um.edu.mo}
\date{}

\begin{document}

\begin{abstract}
For every integer $m\ge2$, we construct new examples of immortal mean curvature flow of smooth embedded connected hypersurfaces in manifolds, which converge to minimal hypersurfaces with multiplicity $m$ as time approaches infinity.
\end{abstract}

\maketitle

\section{Introduction}\label{sec:introduction}
Higher multiplicity convergence is central to the study of geometry and topology using geometric measure theory. For example, dilations of a catenoid in $\mathbb R^3$ converge to a plane with multiplicity $2$ as the scale tends to zero, while its nontrivial topology and high-curvature region disappear in the limit. Understanding such a phenomenon is important, for example, when using mean curvature flow to construct minimal hypersurfaces and study their topology.

The Multiplicity One Conjecture of Ilmanen \cite{Ilmanen} was one of the most important problems in the study of finite-time singularities of mean curvature flow. Bamler and Kleiner \cite{BamlerKleiner} resolved the conjecture by showing that, for a mean curvature flow of closed embedded surfaces in $\mathbb R^3$, every tangent flow at the first singular time has multiplicity one. Ao Sun, Zhihan Wang, and Jinxin Xue \cite{SunWangXue} recently gave an alternative proof using a new monotonicity formula.

In contrast, higher multiplicity can occur as $t\to\infty$. In joint work with Ao Sun \cite{ChenSunEuclidean,ChenSunClosed}, we constructed smooth connected embedded immortal mean curvature flows converging with multiplicity $2$ to a plane in $\mathbb R^3$ and to the middle sphere in $S^n\times[-1,1]$. Guaraco--Lima--Vargas Pallete \cite{GuaracoLimaVargasPallete} described level set flows in which several connected components approach the same minimal surface, producing arbitrarily high multiplicity, and applied their theory to foliations of hyperbolic $3$-manifolds.

We show that every integer $m\ge2$ can occur as the limiting multiplicity of a mean curvature flow that remains smooth, embedded, and connected for all finite time. Throughout the paper, $n,m\ge2$ are integers, $l>0$ is arbitrary, and $S^n$ denotes a round $n$-sphere.

\begin{theorem}\label{thm:application}
There exists a smooth embedded connected immortal mean curvature flow $(M(t))_{t>0}$ in $S^n\times[-l,l]$ with the product metric such that $M(t)$ converges to $S^n\times\{0\}$ with multiplicity $m$ as $t\to\infty$.
\end{theorem}

Of course, one can close up $S^n\times[-l,l]$ to get a closed manifold, or extend it to a complete noncompact manifold. By parabolic rescaling, the round sphere may have any radius.

\subsection{Shape of the immortal mean curvature flow}
Each $M(t)$ is an embedded $n$-sphere contained in $S^n\times(-l,l)$. The convergence is in the sense of varifolds and is smooth on compact subsets away from two antipodal poles, with $m$ sheets. Let $SO(n)$ denote the group of rotations of $S^n$ fixing these two poles. After scaling, the quotient of $S^n\times(-l,l)$ by $SO(n)$ is $[0,\pi]\times(-l,l)$, with coordinates $(x,y)$, where $x$ is the distance from the north pole. The sides $x=0$ and $x=\pi$ correspond to the products of the north and south poles with $(-l,l)$, respectively. The image of $M(t)$ is its \emph{profile curve} $\gamma_t$.

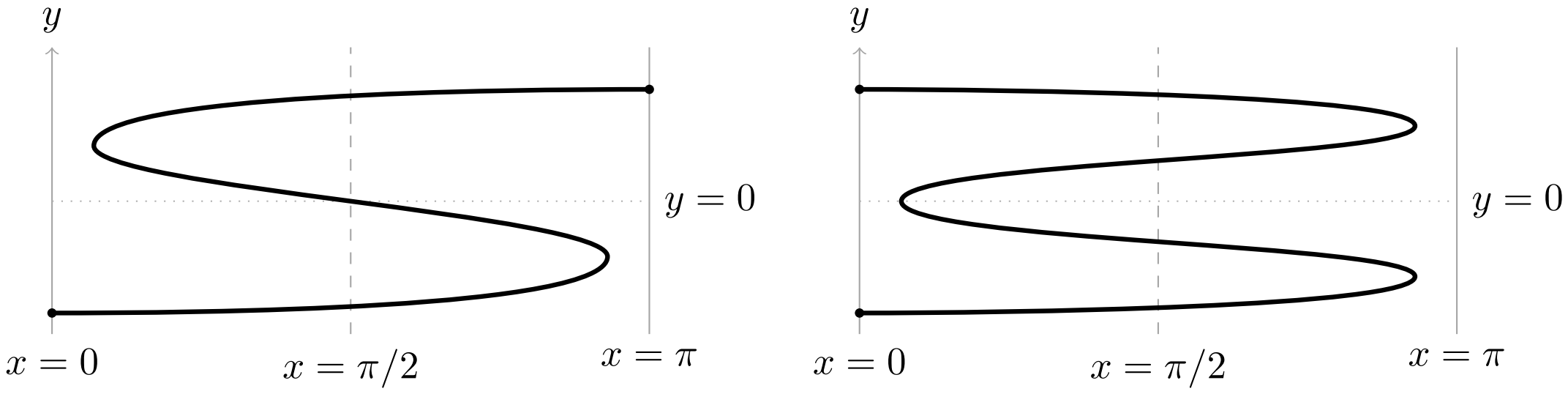
\begin{figure}[htb]
\centering
\begin{tikzpicture}[x=0.9cm,y=1cm]
\begin{scope}
\draw[gray!70,->] (0,-1.20)--(0,1.39) node[above,text=black,font=\small] {$y$};
\draw[gray!70] (6,-1.20)--(6,1.39);
\draw[gray!70,dashed] (3,-1.20)--(3,1.39);
\draw[gray!60,dotted] (0,0)--(6,0) node[right,text=black,font=\small] {$y=0$};
\draw[very thick] (0,-1.01) .. controls (1.45,-1.01) and (5.58,-0.98) .. (5.58,-0.50)
 .. controls (5.58,-0.12) and (0.42,0.12) .. (0.42,0.50)
 .. controls (0.42,0.98) and (4.55,1.01) .. (6,1.01);
\fill (0,-1.01) circle (1.2pt) (6,1.01) circle (1.2pt);
\node[below,font=\small] at (0,-1.20) {$x=0$};
\node[below,font=\small] at (3,-1.20) {$x=\pi/2$};
\node[below,font=\small] at (6,-1.20) {$x=\pi$};
\end{scope}
\begin{scope}[xshift=7.3cm]
\draw[gray!70,->] (0,-1.20)--(0,1.39) node[above,text=black,font=\small] {$y$};
\draw[gray!70] (6,-1.20)--(6,1.39);
\draw[gray!70,dashed] (3,-1.20)--(3,1.39);
\draw[gray!60,dotted] (0,0)--(6,0) node[right,text=black,font=\small] {$y=0$};
\draw[very thick] (0,-1.01) .. controls (1.45,-1.01) and (5.58,-0.96) .. (5.58,-0.68)
 .. controls (5.58,-0.38) and (0.42,-0.37) .. (0.42,0)
 .. controls (0.42,0.37) and (5.58,0.38) .. (5.58,0.68)
 .. controls (5.58,0.96) and (1.45,1.01) .. (0,1.01);
\fill (0,-1.01) circle (1.2pt) (0,1.01) circle (1.2pt);
\node[below,font=\small] at (0,-1.20) {$x=0$};
\node[below,font=\small] at (3,-1.20) {$x=\pi/2$};
\node[below,font=\small] at (6,-1.20) {$x=\pi$};
\end{scope}
\end{tikzpicture}
\caption{The profile curve for $m=3$ (left) and $m=4$ (right).}\label{fig:profile}
\end{figure}

Starting at its lower endpoint on $x=0$, $\gamma_t$ intersects the equator $x=\pi/2$ at $m$ points, turning alternately toward the south and north poles. Between successive intersection points, the point with the smallest spherical distance to the pole of that hemisphere is the \emph{neck point}. As $t\to\infty$, the neck points converge to $(0,0)$ or $(\pi,0)$. Away from the poles the profile curve then consists of $m$ nearly horizontal arcs, all approaching the segment $y=0$. See Figure~\ref{fig:profile} for a schematic illustration.

\subsection{Idea of the construction}
In our previous work \cite{ChenSunEuclidean,ChenSunClosed}, we used a one-parameter interpolation method to control a single neck. Here we must choose one initial hypersurface for which none of the $m-1$ necks pinches in finite time, while all necks shrink to their poles as $t\to\infty$.

We vary the distances from the neck points to their poles in a family of rotationally symmetric hypersurfaces and use the barriers described in Section~\ref{sec:prelim}. Fix an arc between successive intersections with the equator. If its neck point starts sufficiently close to its pole, we can place a shrinking $\lambda$-Angenent curve between the arc and the equator near the neck. By increasing this initial distance, we can instead arrange that a spherical catenoid lies between the pole and the whole arc. The parabolic Sturmian theorem of Angenent \cite{Angenent} preserves the comparison with the catenoid while the flow is smooth and the $m$ intersections with the equator remain transverse.

A parameter value that rules out both comparisons at one neck may depend on the other parameters. We use Brouwer's fixed point theorem to choose one initial hypersurface for which neither comparison occurs at any neck. As long as the $m$ intersections with the equator remain transverse, each arc between successive intersections contains a point at least as close to its pole as the catenoid at the same height. Since the catenoid stays uniformly away from the equator over the height range of the flow, so does the neck point. We show that the $m$ intersections with the equator then remain transverse while the flow is smooth. By Proposition~\ref{prop:neck}, a finite-time singularity would force comparison with a shrinking $\lambda$-Angenent curve at one of the necks, contrary to the choice of initial data.

We first show that the endpoint heights of the profile curve have a common limit. Along a sequence of times tending to infinity, we obtain a stationary varifold limit on the sphere at this height. Its multiplicity is constant, and counting the sheets near the equator gives $m$. Since the area is nonincreasing, its limit is the mass of this varifold, $m\operatorname{Area}(S^n)$. If a neck stayed away from its pole along a sequence of times, the two sheets joined by that neck would miss a fixed neighborhood of the pole, contradicting this area limit. A final vertical translation places the limiting sphere at height zero.

\subsection*{Acknowledgment}
The author is supported by the University of Macau Research Grant (MYRG-\allowbreak SRG2026-\allowbreak 00039-\allowbreak FSC). The author thanks Ao Sun for his interest.

\subsection*{AI declaration}
Before using AI, the author had developed the main ideas and proof strategy and completed a draft. ChatGPT 6 Pro was used to assist with literature searches, presentation and language editing to improve readability and to generate the figures in the introduction. The author takes full responsibility for the final manuscript.

\section{Preliminaries}\label{sec:prelim}
We recall the results from \cite{ChenSunClosed} that will be used later. Up to scaling, the product metric on $S^n\times(-l,l)$ in the $(x,y)$ coordinates is $dx^2+\sin^2x\,g_{S^{n-1}}+dy^2$. Locally, write $x=u(y,t)$ and $y=v(x,t)$ for the vertical graph and horizontal graph of the profile curve. Their graph functions satisfy
\begin{equation}\label{eq:n-vertical}
 u_t=\frac{u_{yy}}{1+u_y^2}-(n-1)\cot u,\qquad
 v_t=\frac{v_{xx}}{1+v_x^2}+(n-1)\cot x\,v_x .
\end{equation}
The distance to the pole is $r=u$ in the northern hemisphere and $r=\pi-u$ in the southern hemisphere; in both cases $r$ satisfies the vertical graph equation.

We use the same barriers as in \cite{ChenSunClosed}: minimal spheres, spherical catenoids, and $\lambda$-Angenent curves. Comparison with the minimal spheres $S^n\times\{a\}$ bounds the height of the flow by its initial height range. A spherical catenoid is a rotationally symmetric minimal hypersurface in the product. Near a neck, its profile curve is a vertical graph $r=\mathcal C(y)$, where $C=\mathcal C(0)\in(0,\pi/2)$ is the minimum distance to the pole and $\mathcal C'(0)=0$. The function $\mathcal C$ is even in $y$ and strictly increasing for $y>0$ until it meets $r=\pi/2$. The height of this intersection tends to zero as $C\to0$. A $\lambda$-Angenent curve is a simple closed geodesic in the half-plane $\{(R,Y):R>0\}$ with metric $R^{2\lambda}e^{-(R^2+Y^2)/2}(dR^2+dY^2)$. Such curves exist for every $\lambda>0$ by the construction in \cite{AngenentDoughnuts}, as explained in \cite{ChenSunClosed}. Fix $0<\lambda<n-1$ and denote this curve by $\mathcal A$, normalized so that $\sqrt{-t}\,\mathcal A$ shrinks to the origin at time zero. We use dilations and vertical translates of $\mathcal A$ in the $(r,y)$ plane. As in our previous work \cite{ChenSunClosed}, each local vertical graph of the shrinking curve satisfies the supersolution inequality wherever the distance $r$ to the pole is sufficiently small.

\section{Main result}
\subsection{Finite-time neckpinches}
Let $M(0)\subset S^n\times(-l,l)$ be a smooth embedded rotationally symmetric $n$-sphere, and let $M(t)$ be its mean curvature flow. Choose a smooth $SO(n)$-equivariant parametrization of $M(0)$ by $S^n$. Using the polar angle $\eta\in[0,\pi]$ on $S^n$, write its profile curve as $\gamma_0(\eta)=(x(\eta),y(\eta))$. The endpoints of $\gamma_0$ lie on $x=0$ or $x=\pi$. Assume that $y_\eta/\sin\eta$ extends to a smooth positive function on $[0,\pi]$.

\begin{proposition}\label{prop:neck}
\looseness=-1 Suppose $x$ has exactly $m-1$ critical points in the interior of $\gamma_0$, all nondegenerate. Assume that the first singular time $T$ is finite and $\gamma_t$ intersects $x=\pi/2$ transversely at exactly $m$ points for $0\le t<T$. Then on at least one arc between successive intersection points, $\min r$ tends to zero along a sequence of times tending to $T$. On each such arc, there are a height $y_*$ and a sequence $t_j\uparrow T$ such that, after translation by $(0,-y_*)$ and dilation by $(T-t_j)^{-1/2}$, the arc at time $t_j$ converges locally in $C^1$ as a vertical graph to the line $r=\sqrt{2(n-1)}$. In particular, there is a sequence $s_j\downarrow0$ such that, at time $t_j$, the height $y_*+s_jY$ lies on this arc and $r(y_*+s_jY,t_j)<s_jR$ for every $(R,Y)\in\mathcal A$.
\end{proposition}

We prove Proposition~\ref{prop:neck} after the following three lemmas.

\begin{lemma}\label{lem:vertical}
The interior of $\gamma_t$ is a vertical graph $x=u(y,t)$ while the flow is smooth. Denote the lower and upper endpoint heights by $a(t)$ and $b(t)$. The number of critical points of $u(\cdot,t)$ does not increase. If the first singular time $T$ is finite, the endpoint heights have limits $a(T)$ and $b(T)$, and $u(\cdot,t)$ converges uniformly on $[a(T),b(T)]$ to a continuous function $u_T$, with smooth convergence locally where $0<u_T<\pi$.
\end{lemma}
\begin{proof}
The graph property follows from the intersection argument of Altschuler--Angenent--Giga \cite{AAG}. Near each endpoint of the profile curve, smoothness and rotational symmetry give a smooth local horizontal graph with $v_r(0,t)=0$. Its equation differs from the Euclidean equation only by the smooth first-order term $(n-1)(\cot r-1/r)v_r$, so the endpoint argument in \cite[Sections~3 and~4]{AngenentPorous} applies. Applying the Sturmian theorem in \cite{Angenent} to $u_y$, whose sign is fixed near each endpoint, shows that the number of critical points cannot increase and decreases whenever a critical point becomes degenerate. The maximum principle makes $a(t)$ nondecreasing and $b(t)$ nonincreasing.

Assume now that $T<\infty$. Set $\tilde v(x,t)=\operatorname{arsinh}(\varepsilon e^{-nt}\cos x)$, which solves the horizontal graph equation. Smoothness and the assumption on $y_\eta/\sin\eta$ give an initial bound for $\sin u\,u_y$. We may therefore choose $\varepsilon>0$ sufficiently small that $|\tilde v_x(u(y,0),0)\,u_y(y,0)|<1$. The same intersection argument, applied to the vertical translates of $\pm\tilde v$, preserves this inequality. Since $-\tilde v_x/\sin x=\varepsilon e^{-nt}/\cosh\tilde v$, we obtain
\[
 |\partial_y\cos u|=\sin u\,|u_y|\le\frac{e^{nT}\sqrt{1+\varepsilon^2}}{\varepsilon}
 \qquad (0\le t<T).
\]

Use Euclidean distance in the standard embedding $S^n\times\mathbb R\subset\mathbb R^{n+2}$. Fix a compact set containing the flow. Since the embedding has bounded second fundamental form, the minimum principle gives
\begin{equation}\label{eq:distance}
 \operatorname{dist}(P,M(t'))^2\le \operatorname{dist}(P,M(t))^2+K(t-t')
 \qquad (t'<t),
\end{equation}
for every $P$ in this set, with $K$ depending only on the set and $n$. Since $y$ and $\cos x$ are Euclidean coordinates, this estimate and the spatial Lipschitz bound give $|\cos u(y,t)-\cos u(y,t')|=O(\sqrt{t-t'})$, uniformly for $y\in[a(t),b(t)]$ and $0\le t'<t<T$.

The endpoint limits exist, and $[a(T),b(T)]\subset[a(t),b(t)]$. The preceding estimates give uniform convergence of $\cos u$, hence of $u$, on $[a(T),b(T)]$ to a continuous limit. The spatial bound also gives $u(y_j,t_j)\to u_T(y)$ whenever $t_j\uparrow T$, $y_j\in[a(t_j),b(t_j)]$, and $y_j\to y$. Where $0<u_T<\pi$, the spatial bound controls $u_y$, and interior parabolic estimates give smooth convergence.
\end{proof}

\begin{lemma}\label{lem:neckheight}
\looseness=-1 Under the hypotheses of Proposition~\ref{prop:neck}, at least one arc between successive intersections with $x=\pi/2$ has $\min r\to0$ along a sequence of times tending to $T$. On each such arc, the neck point converges to $(0,y_*)$ as $t\uparrow T$, and $r_T=\lim_{t\uparrow T}r(\cdot,t)$ vanishes only at $y_*$.
\end{lemma}
\begin{proof}
The $m$ intersections with $x=\pi/2$ give at least $m-1$ critical points, and Lemma~\ref{lem:vertical} gives exactly $m-1$. They cannot become degenerate, since this would decrease the number of critical points. Thus each arc between successive intersection points has exactly one minimum of $r$, and each end arc is a horizontal graph over a hemisphere. We apply the local gradient estimate of Borisenko and Miquel \cite{BM} to each end arc starting at a smooth time sufficiently close to $T$. As in our previous work \cite[(3.4), proof of Lemma~3.7]{ChenSunClosed}, this bounds the gradient near the pole up to $T$. If $\min r$ stayed bounded away from zero on every interior arc, these estimates near the poles and Lemma~\ref{lem:vertical} elsewhere would bound the curvature up to $T$. The flow would then extend smoothly past $T$, a contradiction.

Fix an arc with $\min r\to0$ along a sequence. After passing to a subsequence, let $y_*$ be the limit of its neck height and $\alpha,\beta$ the limits of the heights of its lower and upper endpoints. By uniform convergence and the Lipschitz bound for $\cos u$, $r_T(y_*)=0$ and $r_T(\alpha)=r_T(\beta)=\pi/2$, so $\alpha<y_*<\beta$. Since $r$ decreases to its minimum and then increases, the zero set of $r_T$ in $[\alpha,\beta]$ is an interval $[L,R]\subset(\alpha,\beta)$. Choose a closed height interval containing $[L,R]$ in its interior, contained in $(\alpha,\beta)$, and on which $r_T<\pi/2$. By uniform convergence, this interval contains no intersection with $r=\pi/2$ for all $t$ sufficiently close to $T$. It therefore stays on one arc, which is the chosen arc along the subsequence.

Suppose $L<R$. Choose $\varepsilon>0$ small and let $c=L+\varepsilon$, so that $r_T(c-2\varepsilon)>0=r_T(c+2\varepsilon)$ and $[c-2\varepsilon,c+2\varepsilon]$ lies in the fixed interval above. Following the reflection argument of Altschuler--Angenent--Giga \cite{AAG}, consider $r(c+s,t)-r(c-s,t)$ on $[-2\varepsilon,2\varepsilon]$. By reflection invariance, this difference satisfies a linear equation that is uniformly parabolic on compact time intervals before $T$. Its endpoint values have opposite signs near $T$, so the zero set theorem of Angenent \cite{Angenent} gives a finite, nonincreasing number of zeros, with a strict drop at each multiple zero. The zero at $s=0$ is therefore simple for all $t$ sufficiently close to $T$, and its derivative $2r_y(c,t)$ has a fixed nonzero sign. Since the minimum is the only critical point on this arc, $r_y(\cdot,t)$ is positive on $(c,R)$ if $r_y(c,t)>0$ and negative on $(L,c)$ if $r_y(c,t)<0$. The comparison with a decaying sine function in \cite[proof of Lemma~3.6]{ChenSunClosed}, applied to $|\arctan r_y|$ there, gives a uniform positive lower bound for $|r_y|$ on a smaller interval. Integrating contradicts uniform convergence of $r$ to zero. Hence $L=R=y_*$. Return to the closed height interval chosen around $[L,R]$. For $t$ sufficiently close to $T$, $r(y_*,t)$ is smaller than both endpoint values, so the neck point lies in the interior of this interval. Since $y_*$ is the only zero of $r_T$ there, uniform convergence implies that the neck point tends to $(0,y_*)$ as $t\uparrow T$.
\end{proof}

\begin{lemma}\label{lem:neckbounds}
On an arc whose neck point converges to $(0,y_*)$ as in Lemma~\ref{lem:neckheight}, $\min r(\cdot,t)\ge c\sqrt{T-t}$ for some $c>0$ and all $t$ sufficiently close to $T$. For each fixed $A>0$, $|r_y|$ is uniformly bounded where $r\le A\sqrt{T-t}$ as $t\uparrow T$.
\end{lemma}
\begin{proof}
\looseness=-1 Choose closed height intervals $J'\subset\operatorname{int}J$ about $y_*$, $R<\pi/2$, and $t_0<T$ such that $r<R$ on $J\times[t_0,T)$. By the spherical catenoid estimates in \cite{ChenSunClosed}, the height difference between the first points where the two branches reach $r=R$ tends to zero as $C\to0$, whereas $|\mathcal C'|\to\infty$ uniformly at radii in $[\min_J r(\cdot,t_0),R]$. The first integral for spherical catenoids in \cite[Section~2.2]{ChenSunClosed} gives a tangent spherical catenoid at each point of the graph over $J'\times(t_0,T)$, with minimum radius $C\le r$. Thus we can choose $0<b_0<\min_J r(\cdot,t_0)$ so small that for every spherical catenoid tangent to $r$ at a point of $J'\times(t_0,T)$ with $r<b_0$, the two branches first reach $r=R$ at heights in $J$, and the segment between these points meets the graph of $r(\cdot,t_0)$ transversely at exactly two points. At the endpoint heights of this catenoid segment, $r<R=\mathcal C$ for $t_0\le t<T$. The argument using comparison with catenoids in \cite{AAG} now applies: the Sturmian theorem forces the tangency to have order two with $\mathcal C''>r_{yy}$. The vertical graph equation therefore gives $r_t<0$ at every such point.

\looseness=-1 We next obtain a lower bound for $d(t)=\min r(\cdot,t)$. Choose a smaller closed interval about $y_*$ inside $J'$. By Lemma~\ref{lem:neckheight}, $r_T$ is positive at its endpoints. Choose $0<b<b_0$ smaller than half of both endpoint values, and then $t_1>t_0$ so that $r>b$ at the endpoints and $d(t)<b$ for $t_1\le t<T$. Let $z=-r_t\tan r$ on the part of this interval where $r\le b$. Since $r_t<0$, $z$ has a positive minimum at time $t_1$. It also has a uniform positive lower bound on $r=b$ up to $T$. Indeed, the graph extends smoothly there by Lemma~\ref{lem:vertical}, and the strong maximum principle for the linear equation of $-r_t$ gives $-r_t(y,T)>0$ when $r_T(y)=b$. Differentiating the vertical graph equation in time and substituting $r_t=-z\cot r$, we obtain at a spatial critical point of $z$
\[
 z_t-\frac{z_{yy}}{1+r_y^2}
 =\frac{2r_y^2}{1+r_y^2}\csc^2r\,z(n-z).
\]
Choose $0<\kappa<n-1$ below the minimum of $z$ at $t=t_1$ and on $r=b$. By the minimum principle, $z\ge\kappa$, so $-r_t\ge\kappa\cot r$ where $r<b$. At the neck point this gives $-d'(t)\ge\kappa\cot d(t)$. Since $d(t)\to0$ as $t\uparrow T$, integration gives $-\log\cos d(t)\ge\kappa(T-t)$, which proves $d(t)\ge c\sqrt{T-t}$.

Finally, fix $A>0$ and consider the part of the arc where $r\le A\sqrt{T-t}$. For $t$ sufficiently close to $T$, this part lies in the chosen height interval by Lemma~\ref{lem:neckheight}, and $A\sqrt{T-t}<b$. On either side of the neck point, use $r$ as coordinate. Since $r_t<0$ throughout this part, \eqref{eq:n-vertical} gives
\[
 \frac{d}{dr}\log\sqrt{1+r_y^2}
 =\frac{r_{yy}}{1+r_y^2}\le(n-1)\cot r .
\]
Integrating from $d(t)$, where $r_y=0$, gives $\sqrt{1+r_y^2}\le(\sin r/\sin d(t))^{n-1}$. By the lower bound for $d(t)$, the right hand side is bounded when $r\le A\sqrt{T-t}$.
\end{proof}

\begin{proof}[Proof of Proposition~\ref{prop:neck}]
Let $P$ be the point of $S^n\times\mathbb R$ corresponding to $(r,y)=(0,y_*)$ in Lemma~\ref{lem:neckheight}. Under the standard embedding $S^n\times\mathbb R\subset\mathbb R^{n+2}$, the velocity of $M(t)$ at $(p,y)$ is its Euclidean mean curvature vector plus $(n-|\nabla_{M(t)}y|^2)(p,0)$. This additional force is normal to the product and has length at most $n$. In the monotonicity formula of Huisken \cite{Huisken}, Hirsch and Zhu \cite{HirschZhu} bound the contribution of the force using only its length. Integrating their inequality in rescaled time, we can choose $t_j\uparrow T$ such that, with $\sigma_j=\sqrt{T-t_j}$,
\[
 \int_{\sigma_j^{-1}(M(t_j)-P)}\left|\vec H_{\mathrm{euc}}+\frac{X^\perp}{2}\right|^2 e^{-|X|^2/4}\,d\mathcal H^n\longrightarrow0 ,
\]
where $X$ and $\vec H_{\mathrm{euc}}$ are the position vector and Euclidean mean curvature vector of the rescaled hypersurface.
Since $\operatorname{dist}(P,M(t))\to0$ as $t\uparrow T$, \eqref{eq:distance} gives $\operatorname{dist}(P,M(t))^2\le K(T-t)$. Thus each rescaled hypersurface meets the closed ball of radius $\sqrt K$.

\looseness=-1 In the rescaled height coordinate $\zeta=(y-y_*)/\sigma_j$, write $U_j(\zeta)=r(y_*+\sigma_j\zeta,t_j)/\sigma_j$ for the rescaled vertical graph function. By Lemma~\ref{lem:neckheight}, a fixed height interval about $y_*$ lies on the chosen arc for all $t$ sufficiently close to $T$. Hence every bounded part of the rescaled profile curve lies on this arc for all sufficiently large $j$, and the rescaled heights of its two endpoints tend to $-\infty$ and $+\infty$. By Lemma~\ref{lem:neckbounds}, $U_j$ has a uniform positive lower bound, and $|U_j'|$ is uniformly bounded where $U_j\le A+1$ for each fixed $A$. Thus, about each point with $U_j\le A$, there is a height interval of uniform positive length on which $U_j\le A+1$. Over each such height interval, the area element of the rescaled hypersurface is $(\sin(\sigma_jU_j)/\sigma_j)^{n-1}\sqrt{1+(U_j')^2}\,d\zeta\,d\mathcal H^{n-1}$. On such intervals of bounded rescaled height, both the area density and the Gaussian weight are bounded above and below by positive constants. Take the scalar product of $\vec H_{\mathrm{euc}}+X^\perp/2$ with the unit normal to the graph in the rescaled product pointing toward increasing $r$. The additional force is perpendicular to this normal, and the radial component of $X$ is $\sin(\sigma_jU_j)/\sigma_j$. Thus \eqref{eq:n-vertical} gives
\[
 (\arctan U_j')'=(n-1)\sigma_j\cot(\sigma_jU_j)
 -\frac12\left(\frac{\sin(\sigma_jU_j)}{\sigma_j}-\zeta U_j'\right)+o_{L^2}(1).
\]
On each fixed height interval with the bounds above, this equation gives a uniform $W^{1,2}$ bound for $\arctan U_j'$. After passing to a subsequence, $U_j$ therefore converges in $C^1$ on smaller intervals to a smooth solution $U$ of the self-shrinker equation $(\arctan U')'=(n-1)/U-(U-\zeta U')/2$.

After passing to a diagonal subsequence, the rescaled hypersurfaces converge locally in Hausdorff distance to a nonempty closed set. The rescaled product manifolds converge smoothly on bounded sets to $T_P(S^n\times\mathbb R)\cong\mathbb R^{n+1}$, so the limit lies in this tangent space. The local $C^1$ convergence and the fact that $U_j$ is single-valued show that the limit is locally a single smooth vertical graph without boundary. Each connected component is therefore a properly embedded rotationally symmetric self-shrinking hypersurface, and hence complete. Since its radius is bounded away from zero, it is not a plane through the origin. It cannot be compact, since a height extremum is impossible for a vertical graph. By the classification of Kleene--M{\o}ller \cite[Theorem~2]{KM}, each component must be the round cylinder $U=\sqrt{2(n-1)}$. Covering each compact height interval by finitely many of the graph neighborhoods above gives $C^1$ convergence of $U_j$ on that interval. Dilate $\mathcal A$ by a fixed factor so that its minimum radial coordinate is greater than $\sqrt{2(n-1)}$. Taking $s_j$ to be $\sigma_j$ times this factor proves the comparison asserted in the proposition.
\end{proof}

\subsection{Interpolation family of hypersurfaces}

Consider the curve $x(\eta)=\pi(1-\cos(m\eta))/2$, $y(\eta)=-h\cos\eta$, $0\le\eta\le\pi$, where $h>0$ will be chosen below. Near the endpoints, modify the distance to the pole to be a positive multiple of $\eta$ near $0$ and of $\pi-\eta$ near $\pi$, with smooth transitions to the original curve on which the distance to the pole has nonzero derivative. Number the $m-1$ arcs between successive intersections with $x=\pi/2$ in order of increasing height. On arc $i$, increase the distance to the pole by $\delta_i\chi_i$, where $0\le\chi_i\le1$ is a smooth cutoff equal to one near the minimum and supported away from the endpoints of the arc. We take $\delta=(\delta_1,\ldots,\delta_{m-1})$ as independent parameters. For all sufficiently small positive $\delta_i$, the profile curve generates a smooth embedded $n$-sphere. Let $M^\delta(t)$ denote the mean curvature flow starting from this sphere.

Choose $0<c<\pi/4$ sufficiently small that shrinking dilations of $\mathcal A$ contained in $0<r\le c$ are supersolutions of the vertical graph equation. We also require that, on each arc, the distance to the pole before adding $\delta_i\chi_i$ exceeds $3c$ wherever $\chi_i\ne1$, and that for $0<\delta_i\le3c$ each modified arc stays in its hemisphere and has exactly one critical point, a nondegenerate minimum. This is possible since the cutoffs are constant near the nondegenerate minima and the unmodified distance to the pole has nonzero derivative on the compact transition regions. Then choose $0<h<l/2$ sufficiently small that the spherical catenoid with $\mathcal C(0)=c$ and $\mathcal C'(0)=0$ satisfies $c\le\mathcal C<2c$ on $[-h,h]$. We also require $2h$ times the radius of the given round sphere to be less than $l$.

For $\delta\in(0,3c]^{m-1}$, consider $M^\delta(t)$ before the first time at which it becomes singular or its profile curve fails to have exactly $m$ transverse intersections with $x=\pi/2$. Let $r_i(y,t)$ be the distance to the pole on arc $i$. For $1\le i\le m-1$, let $U_i^+$ be the set of parameters for which $r_i>\mathcal C$ on the whole arc at some such time. Let $U_i^-$ be the set of parameters for which, at some such time $t$, there are a height $y_0$ and a scale $s>0$ such that $y_0+sY$ lies in the interior of the arc and $r_i(y_0+sY,t)<sR<c/2$ for every $(R,Y)\in\mathcal A$. Fix a time at which either comparison holds and, for $U_i^-$, also fix $y_0,s$. Smooth dependence on $\delta$ and compactness preserve the $m$ transverse intersections up to this time, the strict inequalities, and, for $U_i^-$, the inclusion of all heights $y_0+sY$ in the interior of the arc; thus both sets are open in $(0,3c]^{m-1}$.

If $r_i>\mathcal C$ on an arc at some time, the Sturmian theorem in \cite{Angenent} gives $r_i>\mathcal C\ge c$ while the $m$ intersections remain transverse, since $r_i-\mathcal C=\pi/2-\mathcal C>\pi/2-2c>0$ at the endpoints. On the other hand, once the inequality defining $U_i^-$ holds, comparison keeps the radial coordinate of the shrinking curve greater than $r_i$ at the same height. The height interval of the shrinking curve cannot reach an endpoint of the arc, because continuity of the comparison would give $r_i<c/2$ there, whereas $r_i=\pi/2$. Thus $\min r_i<c/2$ while the mean curvature flow is smooth and its profile curve has exactly $m$ transverse intersections with $x=\pi/2$; these conditions cannot both hold through the extinction time of the shrinking curve. These two comparisons therefore cannot occur in either order, so $U_i^+\cap U_i^-=\emptyset$.

When $\delta_i=3c$, the initial arc satisfies $r_i\ge3c>\mathcal C$, so $\delta\in U_i^+$. Let $y_i$ be the initial neck height on arc $i$. Before adding $\delta_i\chi_i$, the distance to the pole vanishes quadratically at $y_i$, so its value at $y_i+sY$ is $O(s^2)$ as $s\downarrow0$, uniformly in $i$ and $(R,Y)\in\mathcal A$. Choose $s>0$ sufficiently small that these heights lie where $\chi_i=1$, these distances are less than $s\min_{\mathcal A}R/2$, and $s\max_{\mathcal A}R<c/2$. Fix $0<\varepsilon<s\min_{\mathcal A}R/2$. If $\delta_i=\varepsilon$, then $r_i(y_i+sY,0)<sR$, so $\delta\in U_i^-$.

On the cube $P=[\varepsilon,3c]^{m-1}$, define $f=(f_1,\ldots,f_{m-1})$ by
\[
 f_i(\delta)=\operatorname{dist}(\delta,P\setminus U_i^+)-\operatorname{dist}(\delta,P\setminus U_i^-).
\]
\looseness=-1 Each $f_i$ is continuous, negative on $\delta_i=\varepsilon$ and positive on $\delta_i=3c$. Brouwer's fixed point theorem applied to the projection of $\delta-f(\delta)$ onto $P$ gives a fixed point, which lies in the interior by these signs and therefore satisfies $f(\delta)=0$. Since $U_i^+\cap U_i^-=\emptyset$, this gives $\delta\notin U_i^+\cup U_i^-$ for every $1\le i\le m-1$. In particular, every arc has $\min r_i\le2c$ as long as the profile curve intersects $x=\pi/2$ transversely at $m$ points.

Let $M(t)=M^\delta(t)$ for this choice of $\delta$. Suppose $\gamma_t$ ceases to have $m$ transverse intersections with $x=\pi/2$ at a finite time when the flow is still smooth. Take limits of the two endpoints of $\gamma_t$ and its $m-1$ neck points along a sequence of times approaching this time. Their $x$-coordinates alternate on the two sides of $x=\pi/2$, at distances at least $\pi/2-2c$ from this line, so there are still $m$ intersection points. There are at least $m-1$ critical points between them, and Lemma~\ref{lem:vertical} leaves none at these intersection points. Thus the intersections remain transverse, a contradiction. By Proposition~\ref{prop:neck}, a finite singular time would allow comparison with a shrinking $\lambda$-Angenent curve on one of the arcs, contradicting the choice of $\delta$. Therefore $M(t)$ exists for all~future~time.

\subsection{Multiplicity \texorpdfstring{$m$}{m} convergence}
We first show that $b(t)-a(t)\to0$. Let $\vec H$ denote the mean curvature vector of $M(t)$ in the product and $\nabla y$ the gradient of the height on $M(t)$. By the first variation formula, $\int_0^\infty\int_{M(t)}|\vec H|^2\,d\mathcal H^n\,dt\le\operatorname{Area}(M(0))<\infty$. Thus there are times $t_j\to\infty$ such that $\int_{M(t_j)}|\vec H|^2\,d\mathcal H^n\to0$. Since $\Delta_{M(t_j)}y=\langle\vec H,\partial_y\rangle$ and $|y|\le h$, integration by parts gives
\[
 \int_{M(t_j)}|\nabla y|^2\,d\mathcal H^n =-\int_{M(t_j)}y\langle\vec H,\partial_y\rangle\,d\mathcal H^n \le h\,\operatorname{Area}(M(0))^{1/2}\left(\int_{M(t_j)}|\vec H|^2\,d\mathcal H^n\right)^{1/2}\longrightarrow0 .
\]
Let $\omega_{n-1}=\operatorname{Area}(S^{n-1})$. Since $y$ increases along $\gamma_t$, integration in arclength $s$ gives
\[
 \int_{M(t)}|\nabla y|\,d\mathcal H^n
 =\omega_{n-1}\int_{a(t)}^{b(t)}\sin^{n-1}u(y,t)\,dy
 \le\omega_{n-1}\bigl(b(t)-a(t)\bigr).
\]
At $t=t_j$, this integral tends to zero by the preceding estimate for $|\nabla y|^2$ and the area bound.

Suppose $a(t)$ and $b(t)$ have distinct limits. After passing to a subsequence, the heights of all neck points and equator intersections converge. Choose a closed interval $J$ of positive length strictly between the limiting endpoint heights and avoiding these finitely many limits. For large $j$, the profile over $J$ lies in a fixed hemisphere and $u(\cdot,t_j)$ is monotone. Since $\int_J\sin^{n-1}u(y,t_j)\,dy\to0$, we have $r(\cdot,t_j)\to0$ uniformly on compact subintervals of $\operatorname{int}J$. Measure $r$ from this hemisphere's pole throughout the comparison. Place a sufficiently small dilation of $\mathcal A$ with $r<c$ in the middle of $J$ by a translation in height. For large $j$, each point of this curve lies farther from the pole than $\gamma_{t_j}$ at the same height. While shrinking, the curve stays in $0<r<c$ and its heights remain in $\operatorname{int}J\subset(a(t),b(t))$. At a first contact, tangency to the smooth vertical graph $\gamma_t$ would make the shrinking curve a local vertical graph as well, so the supersolution inequality excludes contact. At extinction, continuity would force $\gamma_t$ to reach the pole at an interior height, contradicting smoothness. Thus $a(t)$ and $b(t)$ have a common limit $L\in[-h,h]$.

We next determine the multiplicity. Along the same sequence, $\int_{M(t_j)}|\vec H|\,d\mathcal H^n\to0$. Hence the first variations in the product tend to zero in total variation. The area bound and the compactness theorem of Allard \cite{Allard} give a subsequence converging to a stationary integral varifold. Since $a(t_j),b(t_j)\to L$, the limit is supported on the connected sphere $S^n\times\{L\}$; stationarity then implies that its multiplicity is constant. For each regular value $x$ of the projection of $\gamma_t$ onto the $x$-axis, let $k_t(x)$ be the number of intersections of $\gamma_t$ with the vertical line at $x$. There are $m-1$ neck points and each arc has $\min r_i\le2c$. Thus $k_t(x)\le m$ for every regular value and $k_t(x)=m$ for $2c<x<\pi-2c$. For every nonnegative continuous function $\phi$ on $[0,\pi]$, the area formula, $0\le ds-|dx|\le|dy|$, and $\int_{\gamma_t}|dy|=b(t)-a(t)$ give
\[
0\le\int_{M(t)}\phi(x)\,d\mathcal H^n-\omega_{n-1}\int_0^\pi\phi(x)k_t(x)\sin^{n-1}x\,dx\le\omega_{n-1}\max\phi\,\bigl(b(t)-a(t)\bigr).
\]
Choose $\phi\not\equiv0$ supported in $(2c,\pi-2c)$. Since $b(t)-a(t)\to0$ and $k_t=m$ on this interval, the varifold limit has multiplicity $m$. Thus $\operatorname{Area}(M(t_j))\to m\operatorname{Area}(S^n)$. The area is nonincreasing, so $\operatorname{Area}(M(t))$ has the same limit as $t\to\infty$.

Taking $\phi=1$ in the preceding inequality gives $\int_0^\pi(m-k_t)\sin^{n-1}x\,dx\to0$. If the distance from a neck point to its pole stayed bounded below by a positive constant along a sequence of times, the two branches adjacent to that neck would miss a fixed interval of $x$-values near the pole. On this interval $m-k_t\ge2$, contradicting the integral limit. Therefore the distance from every neck point to its pole tends to zero.

\looseness=-1 To show varifold convergence for all times, average a continuous test function on $S^n\times[-h,h]$ over the $SO(n)$ action. The integral estimate for $m-k_t$ and the uniform convergence of $y$ to $L$ imply that the area measures converge to $m$ times the area measure of $S^n\times\{L\}$. Moreover, $\int_{M(t)}|\nabla y|\,d\mathcal H^n\to0$ since $b(t)-a(t)\to0$. Thus the tangent planes converge in measure to the horizontal planes, and $M(t)$ converges in the sense of varifolds with multiplicity $m$.

\looseness=-1 Finally, fix a closed annulus in $S^n$ bounded by two latitudes and disjoint from the poles. For all sufficiently large times, each sheet is a horizontal graph over a slightly larger annulus disjoint from the poles. Since each sheet projects once onto the larger annulus, the area formula, the convergence $y\to L$, and the integral estimate for $|\nabla y|$ give varifold convergence with multiplicity one to the corresponding part of $S^n\times\{L\}$, uniformly on $[t-1,t+1]$ as $t\to\infty$. By the local regularity theorem of White \cite{White}, the convergence is smooth on the smaller annulus. Translate the flow vertically by $-L$. Since $|L|\le h$, the translated flow lies in $S^n\times[-2h,2h]$ and converges to $S^n\times\{0\}$ with multiplicity $m$. Rescale lengths to obtain the given round metric and time by the square of the length factor. By the choice of $h$, the rescaled flow lies in $S^n\times(-l,l)$. This proves Theorem~\ref{thm:application}.

\bibliographystyle{acm}
\bibliography{main}

@article{Allard,
  author = {Allard, William K.},
  title = {On the first variation of a varifold},
  journal = {Ann. of Math. (2)},
  volume = {95},
  number = {3},
  year = {1972},
  pages = {417--491},
  doi = {10.2307/1970868}
}

@article{AAG,
  author = {Altschuler, Steven and Angenent, Sigurd B. and Giga, Yoshikazu},
  title = {Mean curvature flow through singularities for surfaces of rotation},
  journal = {J. Geom. Anal.},
  volume = {5},
  number = {3},
  year = {1995},
  pages = {293--358},
  doi = {10.1007/BF02921800}
}

@article{Angenent,
  author = {Angenent, Sigurd},
  title = {The zero set of a solution of a parabolic equation},
  journal = {J. Reine Angew. Math.},
  volume = {390},
  year = {1988},
  pages = {79--96},
  doi = {10.1515/crll.1988.390.79}
}

@article{AngenentPorous,
  author = {Angenent, Sigurd},
  title = {Solutions of the one-dimensional porous medium equation are determined by their free boundary},
  journal = {J. London Math. Soc. (2)},
  volume = {42},
  number = {2},
  year = {1990},
  pages = {339--353},
  doi = {10.1112/jlms/s2-42.2.339}
}

@incollection{AngenentDoughnuts,
  author = {Angenent, Sigurd B.},
  title = {Shrinking doughnuts},
  booktitle = {Nonlinear diffusion equations and their equilibrium states, 3 ({G}regynog, 1989)},
  series = {Progr. Nonlinear Differential Equations Appl.},
  volume = {7},
  publisher = {Birkh{\"a}user Boston},
  address = {Boston, MA},
  year = {1992},
  pages = {21--38},
  doi = {10.1007/978-1-4612-0393-3_2}
}

@misc{BamlerKleiner,
  author = {Bamler, Richard H. and Kleiner, Bruce},
  title = {On the {M}ultiplicity {O}ne {C}onjecture for mean curvature flows of surfaces},
  year = {2023},
  howpublished = {arXiv:2312.02106},
  url = {https://arxiv.org/abs/2312.02106}
}

@article{BM,
  author = {Borisenko, Alexander A. and Miquel, Vicente},
  title = {Mean curvature flow of graphs in warped products},
  journal = {Trans. Amer. Math. Soc.},
  volume = {364},
  number = {9},
  year = {2012},
  pages = {4551--4587},
  doi = {10.1090/S0002-9947-2012-05425-0}
}

@article{ChenSunClosed,
  author = {Chen, Jingwen and Sun, Ao},
  title = {Mean curvature flow with multiplicity {$2$} convergence in manifolds},
  journal = {Math. Ann.},
  volume = {392},
  number = {2},
  year = {2025},
  pages = {1943--1964},
  doi = {10.1007/s00208-025-03147-0}
}

@article{ChenSunEuclidean,
  author = {Chen, Jingwen and Sun, Ao},
  title = {Mean curvature flow with multiplicity {$2$} convergence in {$\mathbb{R}^3$}},
  journal = {Anal. PDE},
  volume = {19},
  number = {5},
  year = {2026},
  pages = {1029--1060},
  doi = {10.2140/apde.2026.19.1029}
}

@misc{GuaracoLimaVargasPallete,
  author = {Guaraco, Marco A. M. and Lima, Vanderson and Vargas Pallete, Franco},
  title = {Mean curvature flow in homology and foliations of hyperbolic $3$-manifolds},
  howpublished = {arXiv:2105.07504},
  year = {2021},
  note = {To appear in Amer. J. Math.},
  url = {https://arxiv.org/abs/2105.07504}
}

@article{HirschZhu,
  author = {Hirsch, Sven and Zhu, Jonathan J.},
  title = {Uniqueness of blowups for forced mean curvature flow},
  journal = {Int. Math. Res. Not. IMRN},
  volume = {2025},
  number = {4},
  year = {2025},
  pages = {rnaf023},
  doi = {10.1093/imrn/rnaf023}
}

@article{Huisken,
  author = {Huisken, Gerhard},
  title = {Asymptotic behavior for singularities of the mean curvature flow},
  journal = {J. Differential Geom.},
  volume = {31},
  number = {1},
  year = {1990},
  pages = {285--299},
  doi = {10.4310/jdg/1214444099}
}

@misc{Ilmanen,
  author = {Ilmanen, Tom},
  title = {Singularities of mean curvature flow of surfaces},
  year = {1995},
  note = {Preprint, available as arXiv:2601.21133},
  url = {https://arxiv.org/abs/2601.21133}
}

@article{KM,
  author = {Kleene, Stephen J. and M{\o}ller, Niels Martin},
  title = {Self-shrinkers with a rotational symmetry},
  journal = {Trans. Amer. Math. Soc.},
  volume = {366},
  number = {8},
  year = {2014},
  pages = {3943--3963},
  doi = {10.1090/S0002-9947-2014-05721-8}
}

@misc{SunWangXue,
  author = {Sun, Ao and Wang, Zhihan and Xue, Jinxin},
  title = {Multiplicity one for mean curvature flow of surfaces at the first singular time},
  year = {2026},
  howpublished = {arXiv:2612.16874},
  url = {https://arxiv.org/abs/2612.16874}
}

@article{White,
  author = {White, Brian},
  title = {A local regularity theorem for mean curvature flow},
  journal = {Ann. of Math. (2)},
  volume = {161},
  number = {3},
  year = {2005},
  pages = {1487--1519},
  doi = {10.4007/annals.2005.161.1487}
}
\end{document}